\documentclass[10pt,a4paper]{article}
\usepackage[T1]{fontenc}
\usepackage{mathtools}
\usepackage{tikz}
\usetikzlibrary{calc, positioning, arrows.meta, decorations.markings}
\usepackage{amssymb}
\usepackage{amsthm,amsmath}
\usepackage{thmtools,enumerate}
\usepackage{hyperref}
\author{Alper Erdem \\ alpererdem@mersin.edu.tr}
\title{A Note on Lipschitz Uniform Convergence, Lipschitz Exhaustiveness and an Arzelà-Ascoli Type Theorem}
\date{}
\theoremstyle{plain}
\newtheorem{theorem}{Theorem}[section]

\newtheorem{proposition}[theorem]{Proposition}
\newtheorem{corollary}[theorem]{Corollary}

\theoremstyle{definition}
\newtheorem{definition}[theorem]{Definition}

\theoremstyle{remark}
\newtheorem{remark}[theorem]{Remark}

\begin{document}
\maketitle
\begin{abstract} We study Lipschitz analogues of uniform convergence and uniform exhaustiveness for sequences of functions between metric spaces. This type of convergence ensures the Lipschitz continuity of the limit function, even if the members of the function sequence are not continuous. We study several properties of this convergence and its relationship with a new notion of exhaustiveness. Furthermore, we study the preservation of Lipschitz uniform convergence under topological conjugacy. By providing an explicit counterexample, we show that even uniform conjugacy is not sufficient to preserve this type of convergence. We prove that bi-Lipschitz conjugacy guarantees its preservation. Finally, we establish an Arzelà--Ascoli type theorem characterizing Lipschitz exhaustiveness with a fixed constant and pointwise relative compactness on compact metric domains.

\end{abstract}

\section{Introduction}
\label{Sec:1}
In analysis, the way a sequence of functions converges is important for understanding the properties of its limit function. As is well known in classical analysis, pointwise convergence is generally insufficient to preserve properties such as continuity, differentiability, and integrability for the limit function. To overcome this, uniform convergence was introduced to ensure the preservation of these fundamental properties under certain conditions. Under some conditions, uniform convergence allows for the interchange of limits with integral and differential operators. Similarly, in preserving continuity, the Uniform Limit Theorem is a fundamental theorem in real analysis:

If a sequence of continuous functions $(h_n)$ converges uniformly to a limit function $h$, then $h$ is continuous. 

A natural question then arises: does there exist a mode of convergence that guarantees the continuity of the limit function without requiring any additional conditions? The answer is positive. Continuous convergence (often referred to as alpha convergence), which can be traced back to work of Courant \cite{cour} in 1914 , ensures the continuity of the limit function without requiring any additional conditions on the sequence $(h_n)$ itself and defined as:

A sequence of function $(h_n)$ is called alpha convergent to function $h$ on $X$ and denoted by $h_n \to_\alpha h$ if for every $t \in X$ and for every sequence $(t_n) \subset X$ with $t_n \to t$ implies $h_n(t_n) \to h(t)$.

In 2015, Athanassiadou et al. \cite{atha} proved a characterization for alpha convergence of $(h_n)$ to $h$ at $t_0 \in X$ if and only if the following holds:

\[
\forall \varepsilon > 0, \, \exists \zeta > 0, \, \exists n_0 \in \mathbb{N} : \forall t \in N(t_0, \zeta), \, \forall n \geq n_0 \implies \rho(h_n(t), h(t_0)) < \varepsilon
\]
where $N(t_0, \zeta)$ denotes the open ball with radius $\zeta >0$ and center $t_0$. For a comprehensive survey and details about  convergence modes that preserve continuity, readers are encouraged to read \cite{naim, reiw}.

Motivated by alpha convergence, Erdem and Tunç \cite{erdem2025} studied two modes of convergence that guarantee  uniform continuity and Cauchy continuity of the limit function, respectively, called uniform alpha convergence and Cauchy alpha convergence.

Historically, the notion of equicontinuity at a point was introduced independently around the same period by Ascoli and Arzelà. A preliminary form of the theorem was initially proved by Ascoli in \cite{ascoli}, who established a sufficient condition for compactness in function spaces. Subsequently, Arzelà \cite{arzela} proved the necessary condition and provided the first complete, modern form of the result. Later, in 1906, Fréchet \cite{frec} gave the metric space version.  

The concept of exhaustiveness, which has a close relation with the notion of equicontinuity, has emerged as a highly active area of
research. Historically, an early manifestation of this concept was introduced by
Kall \cite{kall} under the name of almost equicontinuity in 1986. Later, the formal foundation of exhaustiveness for function sequences was established by Gregoriades and Papanastassiou \cite{greg}. They also established fundamental connections
between exhaustiveness and alpha convergence. Over the past two decades, the context of exhaustiveness has been significantly expanded (see \cite{caserta, cas, casertaa,erdem22, erdem}). 

Thus, a natural question arises: Can a similar convergence concept be constructed to preserve Lipschitz continuity without requiring the approximating sequence to consist of Lipschitz continuous functions? In this paper, we answer this question affirmatively by introducing the concept of Lipschitz uniform convergence.

\section{Preliminaries}
\label{Sec:2}
We begin by introducing some basic notation. Unless stated otherwise, $X:=(X,d)$ and $Y:=(Y,\rho)$ are metric spaces. The notation $Y^X$ denotes the collection of all functions from $X$ into $Y$, that is,

\[
Y^X=\{h\mid h:X\to Y\}.
\]
The notation $\mathfrak{sf}(Y^X)$ is used for the class of sequences of functions from $X$ into $Y$. When the domain and codomain are clear from the context, we simply write $\mathfrak{sf}$:

\[
\mathfrak{sf}:=\mathfrak{sf}(Y^X)
=\{(h_n)\mid h_n\in Y^X,\; n\in\mathbb{N}\}.
\]
We denote the class of Lipschitz continuous functions from $X$ into $Y$ is denoted by $LC(Y^X)$, while $ULC(Y^X)$ denotes the class of sequences of Lipschitz continuous functions from $X$ into $Y$ with a common Lipschitz constant. 

\[
LC:=LC(Y^X)=\left\{h\in Y^X \,\middle|\, \exists M\geq0 :
\rho(h(t),h(w))\leq M\,d(t,w),\ \forall t,w\in X\right\},
\]
and
\[
ULC:=ULC(Y^X)=\left\{(h_n)\in\mathfrak{sf}\,\middle|\, \exists M\geq0 :
\rho(h_n(t),h_n(w))\leq M\,d(t,w),\ \forall t,w\in X,\ \forall n\in\mathbb N\right\}.
\]

Throughout the study, we use the classical notation for uniform and pointwise convergence for function sequences, $h_n\rightrightarrows h$ and $h_n\to h$, respectively.

\begin{definition}\cite{greg}
	The sequence $(h_n)\in \mathfrak{sf}$ is called \textit{exhaustive} at $t_0$ if for every $\varepsilon>0$ there exists $n_0\in \mathbb{N}$ and $\zeta >0$ such that for all $t\in N(t_0,\zeta)$ and for all $n\geq n_0$ we have  \[ \rho
	\left(h_n(t),h_n(t_0)\right)< \varepsilon .
	\] 
\end{definition}

We next review the notion of uniform exhaustiveness, which is a natural
strengthening of exhaustiveness. In this case, the parameter $\zeta$ and $n_0$ depend
only on $\varepsilon$, and hence the condition is required to hold uniformly for all pairs of
points in $X$.

\begin{definition}\cite{cas}
	$(h_n) \in \mathfrak{sf}$ is called uniform exhaustive on $X$ if for every $\varepsilon > 0$ there exists $n_0 \in \mathbb{N}$ and $\zeta > 0$ such that for all $t,w \in X$ with $d(t,w) < \zeta$ and  for all $n \geq n_0$ we have $\rho(h_n(t), h_n(w)) < \varepsilon$.
\end{definition}

\begin{definition}\cite{erdem2025}
	The sequence $(h_n) \in \mathfrak{sf}$ is called uniform alpha convergent to the function $h \in Y^X$ on $X$ and denoted by $h_n\rightrightarrows_\alpha h$  if for every sequence $(t_n)$ and $(w_n)$ of points of $X$ with the property $d(t_n, w_n) \to 0$, the sequence $\rho(h_n(t_n), h(w_n)) \to 0$. 
\end{definition}

They also \cite{erdem2025} proved the uniform alpha convergence of a sequence of functions $(h_n)$ to $h$ on $X$ is characterized as follows:

For every $\varepsilon > 0$ there exists $n_0 = n_0(\varepsilon) \in \mathbb{N}$ and $\zeta = \zeta(\varepsilon) > 0$  such that for all $n \geq n_0$ and for every $t, w \in X$ with $d(t, w) < \zeta$, we have $\rho(h_n(t), h(w)) < \varepsilon$.

\section{Main Results}
\label{Sec:3}
In this section, we first introduce a new mode of convergence that guarantees the Lipschitz continuity of the limit function, namely Lipschitz uniform convergence, and then we introduce a notion of exhaustiveness to establish a connection between these concepts.
\subsection{Lipschitz Uniform Convergence}
\begin{definition}\label{def1}
	Let $(h_n)\in \mathfrak{sf}$ and $h\in Y^X$ be given. $(h_n)$ is called Lipschitz uniform convergent to $h$ on $X$ and denoted by $h_n \rightrightarrows_L h$ if there exists $M\geq 0$ such that for all $\varepsilon>0$ there exists $n_0=n_0(\varepsilon)\in \mathbb{N}$ such that 
	\[
	\rho \left(h_n(t),h(w)\right) \leq \varepsilon+ M \, d(t,w)
	\]
	for all $t,w\in X$ and for all $n\geq n_0$.
\end{definition}

It is worth noting that Lipschitz uniform convergence guarantees the Lipschitz continuity of the limit function even when none of the functions in the sequence is Lipschitz continuous. For example, let $h:[0,1]\to [0,2]$, $h(t)=t$ and for all $n\in \mathbb{N}$, $h_n:[0,1]\to [0,2]$,
\[
h_n(t)=t+\frac{1}{n}\chi_{\mathbb{Q}}(t),
\]
where $\chi_{\mathbb{Q}}$ denotes the Dirichlet function. Then, none of the functions $h_n$ is continuous at any point, and hence none of them is Lipschitz continuous. However, we have $ h_n\rightrightarrows_L h$.

\begin{remark}\label{remark1}
	As can be clearly seen by choosing $t=w$ in Definition \ref{def1}, Lipschitz uniform convergence is stronger than uniform convergence, that is, if $h_n\rightrightarrows_L h$ then $h_n\rightrightarrows h$.
\end{remark}

A Lipschitz uniform convergent sequence of functions yields a Lipschitz continuous limit:

\begin{proposition}\label{prop1}
	Let $(h_n)\in \mathfrak{sf}$ and $h\in Y^X$ be given. If $h_n\rightrightarrows_L h$, then $h\in LC$.
\end{proposition}
\begin{proof}
	Since $h_n\rightrightarrows_L h$, there exists $M\geq 0$ such that for every $\varepsilon/2>0$ there exists $n_0\in \mathbb{N}$ satisfying 
	\[
	\rho \left(h_n(t),h(w)\right) \leq \frac{\varepsilon}{2}+ M \, d(t,w)
	\]
	for all $t,w\in X$ and for all $n\geq n_0$. Then it is clear that for $t=w$ and for all $n\geq n_0$ we obtain
	\[
	\rho \left(h_n(t),h(t)\right) \leq \frac{\varepsilon}{2}
	\]
	that yields,
	\[
	\begin{array}{cl}
		\rho \left(h(t),h(w)\right) &\leq \rho \left(h(t),h_n(t)\right) + \rho \left(h_n(t),h(w)\right)\\ \\
		&\leq  \frac{\varepsilon}{2} + \frac{\varepsilon}{2}+ M\, d(t,w)\\ \\
		&=\varepsilon+ M\, d(t,w).
	\end{array}
	\]
	Since $\varepsilon>0$ is arbitrary, we get
	\[
	\rho \left(h(t),h(w)\right) \leq M \, d(t,w)
	\]
	for all $t,w\in X$, i.e., $h\in LC$.
\end{proof}

\begin{remark}
	The reverse implication of Remark \ref{remark1} may fail. Consider the functions $h_n:[0,1]\to [0,2]$, $h_n(t)=\sqrt{t}+ 1/n$ ($n\in \mathbb{N})$. It is obvious that $h_n\rightrightarrows h$ where $h:[0,1]\to[0,2]$, $h(t)=\sqrt{t}$ while $h_n\not \rightrightarrows_L h$. Indeed, the limit function is not Lipschitz continuous so that this convergence cannot be Lipschitz uniform.
\end{remark}

Uniform alpha convergence is weaker than Lipschitz uniform convergence:
\begin{proposition}\label{prop2}
	Let $(h_n)\in \mathfrak{sf}$ and $h\in Y^X$ be given. If $h_n\rightrightarrows_L h$, then $h_n\rightrightarrows_\alpha h$.	
\end{proposition}

\begin{proof}
	Let  $h_n\rightrightarrows_L h$ and $\varepsilon>0$ be given. From assumption, there exists $M\geq 0$ such that for given $\varepsilon>0$ there exists $n_0\in \mathbb{N}$ such that for all $t,w\in X$ and for all $n\geq n_0$, we have
	\[\rho \left(h_n(t),h(w)\right) \leq \frac{\varepsilon}{2}+ M \, d(t,w).
	\]
	
	\begin{flushleft}
		Case 1: If $M=0$ then the proof is obvious.
	\end{flushleft}
	\begin{flushleft}
		Case 2: If $M>0$, then choose $\zeta=\frac{\varepsilon}{2M}$, which yields to for all $t,w\in X$ with $d(t,w)<\zeta$ and for all $n\geq n_0$, we acquire
		\[
		\rho \left(h_n(t),h(w)\right) \leq \frac{\varepsilon}{2}+M \, d(t,w) <\frac{\varepsilon}{2}+ M\frac{\varepsilon}{2M}=\varepsilon,
		\]
		that is, $h_n\rightrightarrows_\alpha h$.
	\end{flushleft}
\end{proof}

\begin{remark}
	The reverse implication of Proposition \ref{prop2} may fail. Consider the functions $h_n:[0,1]\to [0,2]$, $h_n(t)=\sqrt[3]{t}+1/n$. It is clear that $h_n\rightrightarrows_\alpha h$ where $h:[0,1]\to [0,2]$, $h(t)=\sqrt[3]{t}$. Since the limit function $h$ is not Lipschitz continuous we have $h_n\not\rightrightarrows_L h$.
\end{remark}

The following theorem characterizes Lipschitz uniform convergence in terms of uniform convergence and the Lipschitz continuity of the limit function. This characterization also leads to conditions on the sequence
alone, which can be used to obtain Lipschitz continuous
limits without identifying the limit in advance.

\begin{theorem}\label{teo4}
	Let $(h_n)\in \mathfrak{sf}$ and $h\in Y^X$ be given. The following are equivalent:
	\begin{enumerate}[(i)]
		\item $h_n\rightrightarrows_L h$.
		\item $h_n\rightrightarrows h$ and $h\in LC$.
	\end{enumerate}
\end{theorem}

\begin{proof}
	$(i)\implies (ii)$ can be obtained with using Remark \ref{remark1} and Proposition \ref{prop1}.
	
	\quad\,\,$(ii)\implies (i)$ Assume that $h_n\rightrightarrows h$ and $h\in LC$. Since $h\in LC$, there exists $M\geq 0$ such that
	\[
	\rho\left(h(t),h(w)\right)\leq M\, d(t,w)
	\]
	for all $t,w\in X$. Now, let $\varepsilon>0$ be given. From uniform convergence, there exists $n_0\in \mathbb{N}$ such that
	\[
	\rho\left(h_n(t),h(t)\right)<\varepsilon
	\]
	for all $t\in X$ and for all $n\geq n_0$. Hence, for all $t,w\in X$ and for all $n\geq n_0$, we get
	\[
	\begin{array}{cl}
		\rho \left(h_n(t),h(w)\right) &\leq \rho \left(h_n(t),h(t)\right) + \rho \left(h(t),h(w)\right) \\ \\
		& \leq \varepsilon + M \, d(t,w),
	\end{array}
	\]
	i.e., $h_n\rightrightarrows_L h$.
	
\end{proof}

\begin{proposition}\label{prop3}
	Let $(h_n)\in \mathfrak{sf}$ and $h\in Y^X$ be given. If $h_n\to h$ and $(h_n)\in ULC$, then $h\in LC$.
\end{proposition}

\begin{proof}
	There exists $M\geq 0$ such that
	\[
	\rho(h_n(t),h_n(w))\leq M\,d(t,w)
	\]
	for all $t,w\in X$ and all $n\in\mathbb N$.
	Fix $t,w\in X$. By pointwise convergence and the continuity
	of $\rho$, we have
	\[
	\rho(h(t),h(w))
	=\lim_{n\to\infty}\rho(h_n(t),h_n(w))
	\leq M\,d(t,w).
	\]
	Since $t,w\in X$ were arbitrary, $h$ is Lipschitz
	continuous with the same constant $M$. Hence, $h\in LC$.
\end{proof}
The following corollary is analogous to the classical Uniform Limit Theorem.
\begin{corollary}
	If $h_n\rightrightarrows h$ and the functions $h_n$ have a common Lipschitz constant $M$, then $h_n\rightrightarrows_L h$.
\end{corollary}
\begin{proof}
	The proof follows directly from combining Theorem \ref{teo4} and Proposition \ref{prop3}.
\end{proof}

\begin{remark}
	In the previous proposition, the uniformly Lipschitz condition cannot be replaced by a Lipschitz condition. Indeed, consider the functions $h_n:[0,2]\to[0,2]$, $h_n(t)=\sqrt{t+1/n}$ for $n\in \mathbb{N}$, which are Lipschitz continuous with Lipschitz constants $M_n=\frac{\sqrt{n}}{2}$ while not uniform Lipschitz, since $h:[0,2]\to [0,2]$, $h(t)=\sqrt{t}$, is not Lipschitz continuous.
\end{remark}

\begin{proposition}
	For given metric spaces  $(X,d)$,$(Y,\rho)$ and $(Z,\mu)$, let $(h_n)\in \mathfrak{sf}$, $h\in Y^X$ and $g\in Z^Y$ be given. If $h_n\rightrightarrows_L h$ and $g\in LC$ then $
	g\circ h_n \rightrightarrows_L g\circ h$.
\end{proposition}

\begin{proof}
	Since $g\in LC$, there exists $L\geq 0$ such that for all $x,y\in Y$ we have
	
	\[
	\mu \left(g(x),g(y)\right) \leq L\,\rho \left(x,y\right).
	\]
	
	Furthermore, from Lipschitz uniform convergence, there exists $M\geq 0$ such that for all $\varepsilon>0$ there exists $n_0\in \mathbb{N}$ such that	
	\[
	\rho \left(h_n(t),h(w)\right) \leq \varepsilon+ M\,d(t,w)
	\]
	for all $n\geq n_0$ and for all $t,w\in X$.
	\begin{flushleft}
		\textbf{Case 1:} If $L=0$, then
		
		\[
		\mu \left(g(h_n(t)),g(h(w))\right)=0
		\]
		
		for all $n\in\mathbb{N}$ and for all $t,w\in X$. Hence,
		
		\[
		g\circ h_n\rightrightarrows_L g\circ h.
		\]
		
	\end{flushleft}
	
	\begin{flushleft}
		\textbf{Case 2:} If $L>0$, for a given $\varepsilon>0$, choose $\varepsilon/L>0$. Then there exists $n_0\in\mathbb{N}$ such that for all $t,w\in X$ and for all $n\geq n_0$,  we obtain
		
		\[
		\rho \left(h_n(t),h(w)\right)
		\leq \frac{\varepsilon}{L}+M\,d(t,w).
		\]
		
		Therefore,
		
		\[
		\begin{aligned}
			\mu \left(g(h_n(t)),g(h(w))\right)
			&\leq L\,\rho \left(h_n(t),h(w)\right)\\
			&\leq L\left(\frac{\varepsilon}{L}+M\,d(t,w)\right)\\
			&=\varepsilon+LM\,d(t,w).
		\end{aligned}
		\]
		
		Thus, $g\circ h_n\rightrightarrows_L g\circ h$.
	\end{flushleft}
\end{proof}

The next theorem is analogous to the classical Cauchy criterion for uniform convergence.

\begin{theorem} \label{cauchytype}
	
	Provided that $Y$ is a complete metric space, the following are equivalent :
	\begin{enumerate}[(i)]
		\item $(h_n)\in \mathfrak{sf}$ is Lipschitz uniform convergent.
		\item There exists $M\geq 0$ such that for every $\varepsilon>0$ there exists $n_0\in \mathbb{N}$ such that $\rho \left( h_n(t),h_m(w) \right) \leq \varepsilon+ M\, d(t,w)$
		for all $t,w\in X$  and for all $n,m\geq n_0$.
		
	\end{enumerate}
\end{theorem}

\begin{proof}
	Assume that there exists $h\in Y^X$ such that $h_n\rightrightarrows_L h$. By Theorem \ref{teo4}, we have $h_n\rightrightarrows h$ and $h\in LC$. Since $h\in LC$, there exists $M\geq 0$ such that $\rho\left(h(t),h(w)\right) \leq M\, d(t,w)$ for all $t,w\in X$. Now, let $\varepsilon>0$ be given. Since $h_n\rightrightarrows h$, there exists $n_0\in \mathbb{N}$ such that $\rho\left(h_n(t),h(t)\right) <\frac{\varepsilon}{2}$ for all $t\in X$ and for all $n\geq n_0$. Therefore, for all $t,w\in X$ and for all $n,m\geq n_0$, we have
	\[
	\begin{array}{cl}
		\rho \left( h_n(t),h_m(w)\right) &\leq \rho \left( h_n(t), h(t)\right) + \rho \left( h(t),h(w)\right)+ \rho \left(h(w),h_m(w)\right) \\ \\
		& <\varepsilon+ M \, d(t,w).
	\end{array}
	\]

	Assume that (ii) holds. By assumption, there exists a constant $M\geq 0$ such that for any given $\varepsilon>0$, there exists $n_0\in \mathbb{N}$ satisfying
	\[
	\rho \left( h_n(t),h_m(w) \right) \leq \varepsilon+ M \, d(t,w)
	\]
	for all $t,w\in X$ and for all $n,m\geq n_0$. First, by choosing $t=w$, we have
	\[
	\rho \left( h_n(t),h_m(t) \right) \leq \varepsilon
	\]
	for all $t\in X$ and for all $n,m\geq n_0$. Hence, for each $t\in X$, the sequence $(h_n(t))$ is a Cauchy sequence in $Y$. Since $Y$ is complete, $(h_n(t))$ converges in $Y$ . Hence, define the limit function $h:X\to Y$ by
	\[
	h(t)=\lim_{m\to\infty}h_m(t)
	\]
	for all $t\in X$.
	
	Now, fix $n\geq n_0$ and let $m\to \infty$. By the continuity of the $\rho$, we have
	\[
	\lim_{m\to\infty} \rho \left( h_n(t),h_m(w) \right)
	=\rho\left(h_n(t),h(w)\right).
	\]
	Therefore,
	\[
	\rho\left(h_n(t),h(w)\right)
	\leq \varepsilon+M\,d(t,w)
	\]
	for all $t,w\in X$ and for all $n\geq n_0$	. Hence, by the definition of Lipschitz uniform convergence, we have $h_n\rightrightarrows_L h$.
\end{proof}

Here, we consider the Lipschitz analogue of uniform exhaustiveness and study its connection with Lipschitz uniform convergence.

\subsection{Lipschitz Exhaustiveness}
\begin{definition}
	Let $(h_n)\in \mathfrak{sf}$ be given. $(h_n)$ is called Lipschitz exhaustive on $X$ if there exists $M \geq 0$ such that for every $\varepsilon>0$ there exists $n_0\in \mathbb{N}$ satisfying
	\[
	\rho \left(h_n(t),h_n(w)\right) \leq \varepsilon+ M \, d(t,w)
	\]
	for all $n\geq n_0$ and for all $t,w\in X$.
\end{definition}

The following proposition generalizes Proposition \ref{prop3} by weakening the uniform Lipschitz condition to Lipschitz exhaustiveness.
\begin{proposition}\label{prope}
	If $h_n \to h$ and $(h_n)$ is Lipschitz exhaustive then $h \in LC$.
\end{proposition}

\begin{proof}
	Since $(h_n)$ is Lipschitz exhaustive, there exists $M \geq 0$ such that for every $\varepsilon > 0$ there exists $n_0 \in \mathbb{N}$ satisfying $\rho(h_n(t), h_n(w)) \leq \frac{\varepsilon}{2} + M\, d(t,w)$ for all $n \geq n_0$ and for all $t,w \in X$. 
	
	Fix $t,w \in X$. From pointwise convergence of $(h_n)$ to $h$, there exists $n_t \in \mathbb{N}$ such that for all $n \geq n_t$ we have $\rho(h_n(t), h(t)) < \frac{\varepsilon}{4}$. Likewise, there exists $n_w \in \mathbb{N}$ such that for all $n \geq n_w$ we have $\rho(h_n(w), h(w)) < \frac{\varepsilon}{4}$.
	
	Hence, for all $n \geq \max\{n_0, n_t, n_w\}$, we get:
	\[
	\begin{array}{cl}
		\rho(h(t), h(w)) &\leq \rho(h(t), h_n(t)) + \rho(h_n(t), h_n(w)) + \rho(h_n(w), h(w)) \\ \\
		&< \frac{\varepsilon}{4} + \left( \frac{\varepsilon}{2} + M\, d(t,w) \right) + \frac{\varepsilon}{4} \\ \\
		&= \varepsilon + M\, d(t,w).
	\end{array}
	\]
	Since $\varepsilon>0$ is arbitrary, we conclude that $\rho(h(t), h(w)) \leq M\, d(t,w)$ for all $t,w \in X$, which means $h \in LC$.
\end{proof}

\begin{theorem}
	$h_n \rightrightarrows_L h$ if and only if $h_n \rightrightarrows h$ and $(h_n)$ is Lipschitz exhaustive.
\end{theorem}

\begin{proof}
	$(\implies)$ Assume that $h_n \rightrightarrows_L h$. By Theorem \ref{teo4}, we have $h_n \rightrightarrows h$ and $h \in LC$. Since $h \in LC$, there exists $M \geq 0$ such that $\rho(h(t), h(w)) \leq M\, d(t,w)$ for all $t,w \in X$. Let $\varepsilon > 0$ be given. From $h_n \rightrightarrows h$, there exists $n_0 \in \mathbb{N}$ such that for all $n \geq n_0$ and for all $t \in X$, we have $\rho(h_n(t), h(t)) < \frac{\varepsilon}{2}$. Thus, we have
	\[
	\begin{array}{cl}
		\rho(h_n(t), h_n(w)) &\leq \rho(h_n(t), h(t)) + \rho(h(t), h(w)) + \rho(h(w), h_n(w)) \\ \\
		&< \frac{\varepsilon}{2} + M\, d(t,w) + \frac{\varepsilon}{2} \\ \\
		&= \varepsilon + M\, d(t,w),
	\end{array}
	\]
	for all $n \geq n_0$ and for all $t,w \in X$, which means $(h_n)$ is Lipschitz exhaustive.
	
	$(\Longleftarrow)$ Assume that $h_n \rightrightarrows h$ and $(h_n)$ is Lipschitz exhaustive. From Proposition \ref{prope}, we have $h \in LC$. Finally, since $h_n \rightrightarrows h$ and $h \in LC$, applying Theorem \ref{teo4} yields $h_n \rightrightarrows_L h$.
\end{proof}

\begin{remark}
	Similar to classical cases, the uniform convergence of $(h_n)$ to $h$ in the previous theorem cannot be replaced with pointwise convergence. Indeed, consider the functions $h_n: \mathbb{R} \to \mathbb{R}$, $h_n(t) = \frac{t}{n}$ for all $n \in \mathbb{N}$. 
	
	It is clear that $(h_n)$ is Lipschitz exhaustive with $M=1$, it yields \[|h_n(t) - h_n(w)| = \frac{1}{n}|t-w| \leq |t-w|.\] Also, it is obvious that $h_n \to 0$. However, $h_n \not\rightrightarrows 0$ on $\mathbb{R}$ because $\sup_{t\in\mathbb{R}} |t/n| = \infty$. Consequently, despite being Lipschitz exhaustive and pointwise convergent, the sequence is not Lipschitz uniform convergent to $0$.
\end{remark}

\subsection{Invariance under Conjugacy}

Now we review the notion of uniform conjugacy defined in Tian and Chen \cite{tian} in 2006.

\begin{definition}\cite{tian}
	Let $(h_n) \in \mathfrak{sf}(X^X)$, $(g_n) \in \mathfrak{sf}(Y^Y)$ and $\varphi \in Y^X$ be a homeomorphism. If for any $n \in \{1, 2, \dots\}$, $g_n(\varphi(t)) = \varphi(h_n(t))$ for every $t \in X$, then $(h_n)$ and $(g_n)$ are said to be conjugate or $\varphi$-conjugate. Also, if $\varphi$ is a uniform homeomorphism then $(h_n)$ and $(g_n)$ are said to be uniformly conjugate or uniformly $\varphi$-conjugate.
\end{definition}

Inspired by the preservation properties of uniform convergence and study \cite{erdemfur}, we investigate the conditions under which Lipschitz uniform convergence is preserved under topological conjugacy.

\begin{definition}
	Let the sequences $(h_n) \in \mathfrak{sf}(X^X)$ and $(g_n) \in \mathfrak{sf}(Y^Y)$ be $\varphi$-conjugate. If the homeomorphism $\varphi: X \to Y$ is bi-Lipschitz (that is, both $\varphi$ and $\varphi^{-1}$ are Lipschitz continuous), then $(h_n)$ and $(g_n)$ are said to be bi-Lipschitz conjugate or bi-Lipschitz $\varphi$-conjugate.
\end{definition}

\begin{theorem}\label{conj}
	Let $(h_n)\in \mathfrak{sf}(X^X)$ and $(g_n)\in \mathfrak{sf}(Y^Y)$ be given, and let $\varphi: X \to Y$ be a bi-Lipschitz homeomorphism. If $(h_n)$ and $(g_n)$ are bi-Lipschitz $\varphi$-conjugate, then $(h_n)$ is Lipschitz uniform convergent to $h\in X^X$ on $X$ if and only if $(g_n)$ is Lipschitz uniform convergent to $g\in Y^Y$ on $Y$, where $g = \varphi \circ h \circ \varphi^{-1}$.
\end{theorem}
\begin{proof}
	Assume that $h_n \rightrightarrows_L h$ on $X$. Since $\varphi$ is a bi-Lipschitz homeomorphism, there exist constants $L_1, L_2 > 0$ such that for all $t_1, t_2 \in X$ and $w_1, w_2 \in Y$ we have
	\[
	d\left(\varphi^{-1}(w_1), \varphi^{-1}(w_2)\right) \leq L_2 \, \rho(w_1, w_2) \quad \text{and} \quad \rho\left(\varphi(t_1), \varphi(t_2)\right) \leq L_1 \, d(t_1, t_2).
	\]
	Since $h_n \rightrightarrows_L h$, there exists $M \geq 0$ such that for any given $\frac{\varepsilon}{L_1} > 0$, there exists $n_0 \in \mathbb{N}$ satisfying
	\[
	d\left(h_n(t_1), h(t_2)\right) \leq \frac{\varepsilon}{L_1} + M \, d(t_1, t_2)
	\]
	for all $n \geq n_0$ and for all $t_1, t_2 \in X$.
	
	Now, let $w_1, w_2 \in Y$ be arbitrary. Choose $t_1 = \varphi^{-1}(w_1)$ and $t_2 = \varphi^{-1}(w_2)$. Using the $\varphi$-conjugacy, $g_n = \varphi \circ h_n \circ \varphi^{-1}$ and $g = \varphi \circ h \circ \varphi^{-1}$, we obtain for all $n \geq n_0$:
	\[
	\begin{array}{cl}
		\rho\left(g_n(w_1), g(w_2)\right) &= \rho\left(\varphi(h_n(t_1)), \varphi(h(t_2))\right) \\ \\
		&\leq L_1 \, d\left(h_n(t_1), h(t_2)\right) \\ \\
		&\leq L_1 \left( \frac{\varepsilon}{L_1} + M \, d(t_1, t_2) \right) \\ \\
		&= \varepsilon + L_1 M \, d\left(\varphi^{-1}(w_1), \varphi^{-1}(w_2)\right) \\ \\
		&\leq \varepsilon + L_1 M L_2 \, \rho(w_1, w_2).
	\end{array}
	\]
	Taking $M' = L_1 M L_2 \geq 0$, we conclude that $\rho\left(g_n(w_1), g(w_2)\right) \leq \varepsilon + M' \, \rho(w_1, w_2)$ for all $n \geq n_0$ and for all $w_1, w_2 \in Y$. Thus, $g_n \rightrightarrows_L g$ on $Y$.
	
	The converse implication follows symmetrically since $\varphi^{-1}$ is also a bi-Lipschitz homeomorphism and $h_n = \varphi^{-1} \circ g_n \circ \varphi$.
\end{proof}

\begin{remark} The following example shows that Theorem \ref{conj} may fail if the bi-Lipschitz assumption is replaced by an arbitrary homeomorphism; even with a uniform homeomorphism, Lipschitz uniform convergence may fail to be preserved. Consider the metric spaces $X=Y=[0,1]$ equipped with the standard Euclidean metrics. Let $\varphi:X\to Y$ be defined by
	\(
	\varphi(t)=t^2.
	\)
	It is clear that $\varphi$ is a homeomorphism with inverse $\varphi^{-1}(w)=\sqrt{w}$. Since $[0,1]$ is compact, both $\varphi$ and $\varphi^{-1}$ are uniformly continuous; hence, $\varphi$ is a uniform homeomorphism. However, $\varphi^{-1}$ is not Lipschitz continuous near $w=0$. Now, define $h_n:X\to X$,
	\[
	h_n(t)=\frac{t+1}{2}+\frac{t(1-t)}{2n}, \qquad n\in\mathbb{N}.
	\]
	with $ h_n\rightrightarrows_L h$
	where $h:X\to X$, $h(t)=\frac{t+1}{2}$. Now, consider the $\varphi$-conjugate sequence $(g_n)$ on $Y$. For $w\in[0,1]$, we have
	\[
	g_n(w)=\varphi\left(h_n(\varphi^{-1}(w))\right)=\left(
	\frac{\sqrt{w}+1}{2}
	+\frac{\sqrt{w}(1-\sqrt{w})}{2n}
	\right)^2
	\]
	with $
	g_n\rightrightarrows 
	g$ where $g(w)=\left(\frac{\sqrt{w}+1}{2}\right)^2$. However, $g$ is not Lipschitz continuous on $[0,1]$. Indeed,
	\[
	g'(w)=\frac{\sqrt{w}+1}{4\sqrt{w}},
	\]
	which is unbounded as $w\to0^+$. By Theorem \ref{teo4}, since the limit function $g$ is not Lipschitz continuous, the sequence $(g_n)$ cannot be Lipschitz uniform convergent to $g$. Thus, Lipschitz uniform convergence is not preserved under mere uniform conjugacy.
\end{remark}

\subsection{An Arzelà-Ascoli Type Theorem}

In this subsection, we establish an Arzelà-Ascoli type
characterization of Lipschitz exhaustiveness with a fixed
constant $M$. On compact metric domains, this condition,
together with pointwise relative compactness, is equivalent
to the requirement that every subsequence contain a uniformly
convergent subsequence whose limit satisfies the
same Lipschitz bound $M$. Following the exhaustiveness
approach in \cite{greg}, the result does not require
continuity of the individual functions.

\begin{theorem}\label{aat}
	Let $X$ be a compact metric space, $Y$ be a metric space,
	$(g_n)\in\mathfrak{sf}(Y^X)$, and $M\geq0$ be given.
	The following are equivalent:
	\begin{enumerate}[(i)]
		\item $(g_n)$ is Lipschitz exhaustive on $X$ with
		the constant $M$, and for every $t\in X$, the set
		$\{g_r(t):r\in\mathbb N\}$ is relatively compact in $Y$.
		
		\item Every subsequence of $(g_n)$ contains
		a subsequence that is Lipschitz uniform
		convergent to some $g\in LC(Y^X)$ satisfying
		\[
		\rho(g(t),g(w))\leq M\,d(t,w)
		\]
		for all $t,w\in X$.
	\end{enumerate}
\end{theorem}

\begin{proof}
	Assume that $(i)$ holds. Since every subsequence of $(g_n)$ also satisfies $(i)$, it suffices to show that $(g_n)$ itself contains a subsequence converging Lipschitz uniformly to some $g\in LC(Y^X)$ with constant $M$.  If $X$ is finite, it is obvious. Assume that $X$ is not finite.
	Since $X$ is a compact metric space, it is separable.
	That is, there exists a countable dense set
	$D=\{t_1,t_2,\ldots\}\subseteq X$ with $\overline{D}=X$.
	Since $\{g_r(t_1):r\in\mathbb N\}$ is relatively compact
	in $Y$, $(g_n(t_1))$ contains a convergent subsequence
	$(g_{k_n^{(1)}}(t_1))$.
	Similarly, $(g_{k_n^{(1)}}(t_2))$ contains a convergent
	subsequence $(g_{k_n^{(2)}}(t_2))$.
	Proceeding inductively, we obtain nested sequences
	of indices
	\[
	(k_n^{(1)})\supseteq(k_n^{(2)})\supseteq\cdots
	\supseteq(k_n^{(p)})\supseteq(k_n^{(p+1)})
	\supseteq\cdots
	\]
	such that, for each $i\in\mathbb N$,
	$(g_{k_n^{(i)}}(t_i))$ converges in $Y$. We define the diagonal sequence of functions $	h_n:=g_{k_n^{(n)}}$. By construction, for each $i\in\mathbb N$,
	$(h_n(t_i))_{n\geq i}$ is a subsequence of
	$(g_{k_n^{(i)}}(t_i))$, hence it converges in $Y$.
	Thus, $(h_n(t))$ converges for every $t\in D$.
	
	Since $(g_n)$ is Lipschitz exhaustive, $(h_n)$ is also
	Lipschitz exhaustive with the same constant $M\geq0$.
	Let $\varepsilon>0$ be given.
	There exists $n_0\in\mathbb N$ such that
	\[
	\rho(h_n(t),h_n(w))
	\leq\frac{\varepsilon}{4}+M\,d(t,w)
	\]
	for all $t,w\in X$  and all $n\geq n_0$.
	
	Choose $\lambda=\varepsilon/(8(M+1))$.
	By compactness of $X$ and density of $D$, one can choose
	$w_1,\ldots,w_r\in D$ such that every $t\in X$ satisfies
	$d(t,w_i)<\lambda$ for some $i\in\{1,\ldots,r\}$.
	Since each $(h_n(w_i))$ converges, there exists
	$n_1\in\mathbb N$ such that
	\[
	\max_{1\leq i\leq r}\rho(h_n(w_i),h_j(w_i))
	<\frac{\varepsilon}{4}
	\qquad(n,j\geq n_1).
	\]
	Now, for every $t\in X$ and all $n,j\geq\max\{n_0,n_1\}$,
	choosing $w_i$ with $d(t,w_i)<\lambda$, we obtain
	\[
	\begin{aligned}
		\rho(h_n(t),h_j(t))
		&\leq \rho(h_n(t),h_n(w_i))
		+\rho(h_n(w_i),h_j(w_i))
		+\rho(h_j(w_i),h_j(t))\\
		&<\frac{3\varepsilon}{4}+2M\lambda\\
		&<\varepsilon.
	\end{aligned}
	\]
	Thus, for each $t\in X$, the sequence $(h_n(t))$
	is Cauchy in $Y$.
	Since $\{g_n(t):n\in\mathbb N\}$ is relatively compact
	in $Y$, $(h_n(t))$ contains a convergent subsequence
	in $Y$. Being Cauchy, $(h_n(t))$ itself converges in $Y$. Let $g(t):=\lim_{n\to\infty}h_n(t)$ for each $t\in X$.
	As $j\to\infty$ in
	$\rho(h_n(t),h_j(t))<\varepsilon$, we obtain
	\[
	\rho(h_n(t),g(t))\leq\varepsilon
	\]
	for all  $t\in X$ and all $n\geq\max\{n_0,n_1\}$.
	Since $\varepsilon>0$ is arbitrary,
	$h_n\rightrightarrows g$. Moreover, as $n\to\infty$ in
	\[
	\rho(h_n(t),h_n(w))
	\leq\frac{\varepsilon}{4}+M\,d(t,w)
	\]
	which implies
	\[
	\rho(g(t),g(w))
	\leq\frac{\varepsilon}{4}+M\,d(t,w)
	\qquad(t,w\in X).
	\]
	Since $\varepsilon>0$ is arbitrary, we have
	\[
	\rho(g(t),g(w))\leq M\,d(t,w)
	\]
	for all $t,w\in X$, i.e., $g\in LC(Y^X)$.
	By Theorem \ref{teo4}, we conclude that
	$h_n\rightrightarrows_L g$.
	
	On the other hand, assume that $(ii)$ holds. Fix $t\in X$.
	Let $(y_n) \subset \overline{\{g_r(t):r\in\mathbb N\}}$ be given.
	For every $n\in\mathbb N$, choose $m_n\in\mathbb N$
	such that
	\[
	\rho(y_n,g_{m_n}(t))<\frac1n.
	\]
	
	If $(m_n)$ is bounded, there exist $m\in\mathbb N$
	and indices $n_1<n_2<\cdots$ such that
	$m_{n_k}=m$ for all $k\in\mathbb N$.
	Therefore,
	\[
	\rho(y_{n_k},g_m(t))
	=\rho(y_{n_k},g_{m_{n_k}}(t))
	<\frac1{n_k}\to0.
	\]
	Thus, $y_{n_k}\to g_m(t)$.
	
	If $(m_n)$ is unbounded, by $(ii)$ we can choose
	indices $n_1<n_2<\cdots$ such that $(m_{n_k})$
	is strictly increasing and $
	g_{m_{n_k}}\rightrightarrows_L g$ for some $g\in LC(Y^X)$.
	In particular, $g_{m_{n_k}}(t)\to g(t)$.
	Therefore,
	\[
	\begin{aligned}
		\rho(y_{n_k},g(t))
		&\leq \rho(y_{n_k},g_{m_{n_k}}(t))
		+\rho(g_{m_{n_k}}(t),g(t))\\
		&<\frac1{n_k}
		+\rho(g_{m_{n_k}}(t),g(t))\to0.
	\end{aligned}
	\]
	
	Thus, every sequence in
	$\overline{\{g_r(t):r\in\mathbb N\}}$
	has a convergent subsequence which implies this closure is compact.
	Hence, $\{g_n(t):n\in\mathbb N\}$ is relatively compact
	in $Y$ for every $t\in X$.
	
	Now, suppose that $(g_n)$ is not Lipschitz exhaustive
	with the constant $M$.
	Then there exist $\varepsilon_0>0$, a subsequence
	$(g_{n_k})$, and sequences $(t_k),(w_k)\subseteq X$
	such that
	\[
	\rho(g_{n_k}(t_k),g_{n_k}(w_k))
	>\varepsilon_0+M\,d(t_k,w_k)
	\]
	for all $k\in\mathbb N$. By $(ii)$, $(g_{n_k})$ contains a subsequence
	$(g_{n_{k_j}})$ such that
	$g_{n_{k_j}}\rightrightarrows_L g$,
	where
	\[
	\rho(g(t),g(w))\leq M\,d(t,w)
	\]
	for all $t,w\in X$.
	By Remark \ref{remark1},
	$g_{n_{k_j}}\rightrightarrows g$.
	Hence, there exists $n_0\in\mathbb N$ such that
	\[
	\rho(g_{n_{k_j}}(t),g(t))
	<\frac{\varepsilon_0}{2}
	\]
	for all $t\in X$ and all $j\geq n_0$.
	Therefore,	we obtain
	\[
	\begin{aligned}
		\rho(g_{n_{k_j}}(t),g_{n_{k_j}}(w))
		&\leq \rho(g_{n_{k_j}}(t),g(t))
		+\rho(g(t),g(w))
		+\rho(g(w),g_{n_{k_j}}(w))\\
		&<\frac{\varepsilon_0}{2}
		+M\,d(t,w)+\frac{\varepsilon_0}{2}\\
		&=\varepsilon_0+M\,d(t,w)
	\end{aligned}
	\]
	for all $t,w\in X$ and all $j\geq n_0$. Choosing $t=t_{k_j}$ and $w=w_{k_j}$ contradicts
	the choice of $(g_{n_k})$, $(t_k)$, and $(w_k)$.
	Thus, $(g_n)$ is Lipschitz exhaustive with
	the constant $M$.
\end{proof}

When $Y$ is compact in Theorem \ref{aat}, we can give the following corollary. 
\begin{corollary}
	Let $X$ and $Y$ be compact metric spaces and
	$(g_n)\in\mathfrak{sf}(Y^X)$ be given.
	If $(g_n)$ is Lipschitz exhaustive, then $(g_n)$
	contains a subsequence $(g_{n_k})$ that is Lipschitz
	uniform convergent to some $g\in LC(Y^X)$.
\end{corollary}

\begin{remark}
	In Theorem \ref{aat}, the limit functions in $(ii)$
	must have a common Lipschitz constant. If this condition
	is replaced by Lipschitz continuity alone, the implication
	$(ii)\implies(i)$ may fail, as the following example shows.	Let $X=Y=[0,1]$ with the Euclidean metric.
	For every $n\in\mathbb N$, define
	$h_n:[0,1]\to[0,1]$ by
	\[
	h_n(t)=\min\left\{nt,\frac1n\right\}.
	\]
	Each $h_n$ is Lipschitz continuous with constant $n$,
	and
	\[
	0\leq h_n(t)\leq\frac1n
	\]
	for all $t\in[0,1]$.
	Consider the sequence
	\[
	(g_n)=(h_1,h_1,h_2,h_1,h_2,h_3,\ldots),
	\]
	which satisfies
	\[
	\forall m,n_0\in\mathbb N,\quad
	\exists n\in\mathbb N:
	\quad n\geq n_0,\quad g_n=h_m.
	\]
	
	Let $(g_{n_k})$ be any subsequence of $(g_n)$
	and write $g_{n_k}=h_{m_k}$.
	If $(m_k)$ is bounded, there exist $m\in\mathbb N$
	and indices $k_1<k_2<\cdots$ such that
	$m_{k_j}=m$ for all $j\in\mathbb N$.
	Therefore, $g_{n_{k_j}}=h_m$ for all $j\in\mathbb N$,
	which gives
	\[
	g_{n_{k_j}}\rightrightarrows_L h_m.
	\]
	
	If $(m_k)$ is unbounded, we can choose a subsequence
	$(m_{k_j})$ with $m_{k_j}\to\infty$.
	Then
	\[
	0\leq g_{n_{k_j}}(t)
	=h_{m_{k_j}}(t)
	\leq\frac1{m_{k_j}}
	\]
	for all $t\in[0,1]$, which gives
	$g_{n_{k_j}}\rightrightarrows0$.
	By Theorem \ref{teo4},
	$g_{n_{k_j}}\rightrightarrows_L0$.
	Thus, every subsequence of $(g_n)$ contains a subsequence that is Lipschitz uniform convergent
	to a Lipschitz continuous function.
	
	However, $(g_n)$ is not Lipschitz exhaustive.
	Indeed, suppose that it is Lipschitz exhaustive
	with some constant $M\geq0$.
	Choose $m\in\mathbb N$ as $m>M$ and let
	\[
	\varepsilon=\frac{m-M}{2m^2}>0.
	\]
	For $t=0$ and $w=1/m^2$, we have
	\[
	|h_m(w)-h_m(t)|
	=\frac1m
	>\frac{m+M}{2m^2}
	=\varepsilon+M|w-t|.
	\]
	For every $n_0\in\mathbb N$, there exists $n\geq n_0$
	such that $g_n=h_m$. Therefore,
	\[
	|g_n(w)-g_n(t)|
	=|h_m(w)-h_m(t)|
	>\varepsilon+M|w-t|.
	\]
	This contradicts Lipschitz exhaustiveness.
\end{remark}

\section{Conclusion}
\label{Sec:4}
To conclude, we studied the concept of Lipschitz uniform convergence and notion of Lipschitz exhaustiveness for function sequences in metric spaces and systematically established its fundamental properties. We demonstrated that this mode of convergence ensures Lipschitz continuity of the limit function, doing so even when members of the function sequence lack continuity. Moreover, we provided a Cauchy-type characterization in complete metric spaces and proved its stability under composition with Lipschitz functions. Also, we get some connection between Lipschitz uniform convergence and Lipschitz exhaustiveness. Furthermore, we study the preservation of Lipschitz uniform convergence under topological conjugacy. By providing an explicit counterexample, we show that even uniform conjugacy is not sufficient to preserve this convergence. We prove that bi-Lipschitz conjugacy guarantees its preservation. Finally, we establish an Arzelà-Ascoli type theorem characterizing Lipschitz exhaustiveness with a fixed constant and pointwise relative compactness on compact metric domains. We prove that these conditions are equivalent to the property that every subsequence contains a subsequence that is Lipschitz uniform convergent to a limit satisfying the same Lipschitz bound. This result does not require continuity
of the individual functions. We also provide an example showing that Lipschitz continuity of the limit functions alone is not sufficient for the converse implication.

\section*{Conflict of interest}
The author declares that they have no conflict of interest.

\section*{Acknowledgment}

\end{document}